\documentclass[preprint,12pt,nopreprintline]{elsarticle}

\usepackage[OT1]{fontenc}
\usepackage{amsmath,amssymb,amsthm}
\usepackage{tikz}
\usetikzlibrary{arrows.meta}
\usepackage{needspace}
\usepackage{xurl}
\usepackage[hidelinks]{hyperref}
\newtheorem{theorem}{Theorem}
\newtheorem{lemma}[theorem]{Lemma}
\newtheorem{proposition}[theorem]{Proposition}
\newtheorem{problem}{Problem}
\newtheorem{conjecture}[problem]{Conjecture}
\newtheorem{remark}[theorem]{Remark}
\newcommand{\odd}{\operatorname{odd}}
\newcommand{\Ftwo}{\mathbb{F}_2}
\DeclareMathOperator{\diam}{diam}

\begin{document}

\begin{frontmatter}
\title{Counterexamples to a conjecture of Bouchet on the diameter
	of even delta-matroids}
\renewcommand{\thefootnote}{\fnsymbol{footnote}}

\author{Pengxiang Wang, Qi Yan\footnote{Corresponding author: Qi Yan (yanq@lzu.edu.cn).}\\
	\small School of Mathematics and Statistics, Lanzhou University, P. R. China\\
	\small{\tt Email: wangpx2026@lzu.edu.cn; yanq@lzu.edu.cn}\\
}
\hypersetup{pdfauthor={Pengxiang Wang, Qi Yan}}

\begin{abstract}
	Andersen, Bouchet and Jackson (1996) proposed an odd-component
	condition and asked whether it guarantees the existence of two
	orthogonal directed Euler circuits in a connected \(2\)-regular digraph.
	We construct a connected loopless counterexample of every even
	order \(n\geq 12\). We also show that the odd-component min--max identity for covering
	a tight \(2\)-matroid with two bases is equivalent to a conjecture
	of Bouchet on the diameter of even delta-matroids, recorded by
	Geelen in 1995. Our construction yields connected tight
	Eulerian \(2\)-matroids with zero odd-component bound and arbitrarily
	large covering deficiency, thereby disproving the conjecture even for
	binary delta-matroids.
\end{abstract}

\end{frontmatter}

\section{Introduction}\label{sec:intro}

In a \(2\)-regular digraph, each vertex has indegree and outdegree
two. Two directed Euler circuits are \emph{orthogonal} (or
\emph{compatible}) if they pair the incoming and outgoing arcs
differently at every vertex. Andersen, Bouchet and Jackson \cite{abj} proved
an inequality implying that the odd-component condition
\eqref{eq:abj} is necessary for the existence of such a pair.
Section~\ref{sec:interlace} defines the splitting operations
used in this condition. The sufficiency direction of their
Problem~3 is the following question.

\begin{problem}[Andersen--Bouchet--Jackson
	{\cite{abj}}]\label{prob:abj}
	Does every connected \(2\)-regular digraph satisfying the odd-component
	condition \eqref{eq:abj} have two orthogonal directed Euler circuits?
\end{problem} 

For directed Euler circuits, Bouchet and Jackson
\cite{bouchetjackson2000} expressed the existence of
an orthogonal pair as a partition into two sets indexing
nonsingular principal submatrices of an interlacement matrix.
Geelen, Iwata and Murota \cite{gim} obtained a
polynomial-time algorithm through linear delta-matroid parity,
answering Problem~4 of \cite{abj}. For undirected \(4\)-regular graphs, Bouchet
\cite{bouchet1993} extended Jackson's characterization
of graphs with three pairwise compatible Euler tours to a
min--max formula.

For embedded graphs, the related problem concerns orthogonal
\(A\)-trails. Kotzig \cite{kotzig1968eulerian} showed that every
connected \(4\)-regular plane graph has an \(A\)-trail, an Euler
circuit whose successive edges are adjacent in the cyclic order
at their common vertex. Andersen, Bouchet and Jackson \cite{abj}
characterized the \(4\)-regular plane graphs with two orthogonal
\(A\)-trails and also studied the projective plane and the torus.
Yan and Jin \cite{yanjin2022atrails} subsequently characterized,
in terms of twisted duals, the Eulerian embedded graphs that
admit two orthogonal \(A\)-trails. Their characterization also
applies to graphs without a checkerboard colouring.

We give counterexamples to the sufficiency of the odd-component
condition.

\begin{theorem}\label{thm:main}
	For every even integer \(n\geq 12\), there exists a connected loopless
	\(2\)-regular directed multigraph on \(n\) vertices satisfying
	\eqref{eq:abj} and having no two orthogonal directed Euler circuits.
\end{theorem}

The construction replaces each vertex of a bidirected cycle with an
odd-order directed path whose arcs are doubled. For the entire family,
we determine the minimum number of common transitions of two directed
Euler circuits and the maximum excess in \eqref{eq:abj}
(Theorem~\ref{thm:family}).

Bouchet \cite{multi1} asked for a characterization of the
\(2\)-matroids whose ground sets can be covered by two bases
and raised a related min--max question in the tight case.
Motivated by that question and by the odd-component condition
\eqref{eq:abj}, we consider the following formulation.
For a tight \(2\)-matroid \(Q\), the \emph{covering deficiency}
\(\delta(Q)\) is the minimum number of ground-set elements
left uncovered by two bases of \(Q\). The odd-component bound
\(\beta(Q)\) is defined in \eqref{eq:multibound}.

\begin{problem}
	\label{prob:tight}
	Does \(\delta(Q)=\beta(Q)\) hold for every tight \(2\)-matroid \(Q\)?
\end{problem}

Geelen \cite{thesis} recorded a conjecture of Bouchet on the
diameter of even delta-matroids.

\begin{conjecture}[\cite{thesis}]\label{prob:diameter}
	Let \(M=(V,\mathcal F)\) be an even delta-matroid. For each
	\(F\in\mathcal F\), let \(G_F\) be the fundamental graph of \(M\)
	with respect to \(F\), and let \(\nu(G_F)\) denote its maximum
	matching size. Then
	\[
	\max_{F_1,F_2\in\mathcal F}|F_1\triangle F_2|
	=
	2\min_{F\in\mathcal F}\nu(G_F).
	\]
\end{conjecture}

In Section~\ref{sec:multimatroids} we prove that the min--max identity
in Problem~\ref{prob:tight} holds for every tight \(2\)-matroid if and
only if Conjecture~\ref{prob:diameter} holds
(Proposition~\ref{prop:generalbound}). We construct tight Eulerian
\(2\)-matroids with zero odd-component bound and arbitrarily large
covering deficiency (Theorem~\ref{thm:gap}). These examples refute the min--max identity and, by the equivalence,
disprove Conjecture~\ref{prob:diameter}.

\section{Interlacement and odd components}\label{sec:interlace}

\subsection{Transitions and the odd-component condition}

We allow parallel arcs. Connectivity of a digraph refers to
connectivity of its underlying undirected multigraph. A digraph is
\emph{balanced} if the indegree equals the outdegree at every
vertex. For a balanced digraph \(G\) with total degree at most four at every vertex,
write
\[
V_4(G)=\{v\in V(G):d_G(v)=4\},
\]
where \(d_G(v)\) is the total degree of \(v\). Write \(\odd(G)\)
for the number of connected components \(C\) of \(G\) with
\(|V_4(C)|\) odd.

A \emph{directed Euler circuit} is a directed closed trail that uses
each arc exactly once. Andersen, Bouchet and Jackson \cite{abj} refer to it
as a \emph{closed Euler trail}. At a degree-four vertex
of a balanced digraph, a \emph{directed transition} pairs the two
incoming arcs bijectively with the two outgoing arcs. At a vertex of total degree two, the unique incoming arc
must be paired with the unique outgoing arc. Choosing a transition at every
degree-four vertex gives a directed transition system and partitions
the arcs into directed closed trails. An Euler circuit induces the
pairing that it follows at each vertex.

A \emph{directed partial transition system} \(B\) on \(G\) specifies
a transition at each vertex of a set \(S\subseteq V_4(G)\).
We call \(S\) the domain of \(B\) and write \(|B|:=|S|\) for
the number of vertices at which \(B\) specifies a transition.

To obtain \(G^B\), split each \(v\in S\) into two new vertices,
each incident with one incoming arc at \(v\) and the outgoing
arc paired with it by \(B\). The resulting digraph is balanced
and satisfies \(V_4(G^B)=V_4(G)\setminus S\).

We use the two-edge-cut splitting operation of Andersen, Bouchet
and Jackson \cite{abj}. Let \(C\) be a component of a balanced digraph with total degree at most four at every vertex, and let \(U(C)\) denote its underlying undirected
multigraph. A \emph{proper two-edge cut} is a cut
\(\delta_{U(C)}(X)\) of size two such that both \(X\) and
\(Y=V(C)\setminus X\) contain a vertex of total degree four.
We call \(X\) and \(Y\) the two shores of the cut.

By balance, the number of arcs from \(X\) to \(Y\) equals the
number from \(Y\) to \(X\). Thus the two cut arcs can be written
as \(x\to y\) and \(z\to w\), with \(x,w\in X\) and \(y,z\in Y\).
To split along the cut, delete these two arcs and add the directed
paths
\[
x\to p_X\to w
\qquad\text{and}\qquad
z\to p_Y\to y,
\]
where \(p_X\) and \(p_Y\) are new vertices of indegree and outdegree
one. The operation preserves the indegree and outdegree of every
existing vertex. It separates the two shores, each of which contains
a vertex of total degree four, and hence increases the number of
components containing such a vertex.

Starting from \(G\), repeat the splitting operation until no proper
two-edge cut remains. Any digraph obtained in this way is called
a \emph{terminal digraph} of \(G\).

Let \(D\) be a \(2\)-regular digraph. For a directed partial
transition system \(B\) on \(D\), write \((D^B)'\) for any terminal
digraph of \(D^B\). By Lemma~\ref{lem:cut}, the value of
\(\odd((D^B)')\) is independent of the choice of terminal digraph.
The odd-component condition of Andersen, Bouchet and
Jackson~\cite{abj} requires that
\begin{equation}\label{eq:abj}
	\odd\bigl((D^B)'\bigr)\le |B|
\end{equation}
for every directed partial transition system \(B\) on \(D\).

\subsection{Interlacement and matchings}

For a directed Euler circuit \(T\), its \emph{interlacement graph} \(H_T\) has
the vertices of total degree four as its vertex set. Two vertices are
adjacent if their two visits alternate in the cyclic order along \(T\).
Let \(A_T\) be the adjacency matrix of \(H_T\) over \(\Ftwo\). For \(F\subseteq V(H_T)\), let \(A_T[F]\) denote the principal
submatrix of \(A_T\) with rows and columns indexed by \(F\).
Switching the pairing of \(T\) at each vertex in \(F\) gives a
directed circuit partition. By the Cohn--Lempel equality
\cite{cl}, the number of circuits in this partition is
\begin{equation}\label{eq:cl}
	1+\dim_{\Ftwo}\ker A_T[F].
\end{equation}

Traldi \cite{traldi} gives the directed
circuit-partition formulation for \(2\)-regular digraphs.
If the component has a vertex of total degree four, suppressing
its vertices of total degree two preserves the circuit count
and the interlacement of the remaining vertices. If there are
no vertices of total degree four, then \(F=\varnothing\), so the original Euler circuit is unchanged and the formula holds directly.  In particular, the changed pairings give an Euler
circuit exactly when \(A_T[F]\) is nonsingular. We take the empty matrix to
be nonsingular. Relative to \(T\), two Euler circuits are orthogonal
exactly when their sets of changes are complementary.

Burns and Muche \cite{burnsmuche2011} describe the
correspondence between strongly irreducible double occurrence
words and connected interlacement graphs.

Choose an arbitrary directed Euler circuit
in each component of \(G\) that contains an arc. Let \(T\) denote
the resulting family of circuits, and let \(H_T\) be the disjoint
union of their interlacement graphs. For a simple graph \(H\),
write \(o(H)\) for the number of its connected components of odd order.

Traldi \cite{traldi2015transition} relates decompositions of double
occurrence words to separations of \(4\)-regular graphs. The
following lemma gives the odd-component identity for the
two-edge-cut splitting operation defined above.

\begin{lemma}\label{lem:cut}
	Let \(G\) be a balanced digraph with total degree at most four at every vertex.
	Then every terminal digraph \(G'\) of \(G\) satisfies
	\[
	\odd(G')=o(H_T).
	\]
\end{lemma}

\begin{proof}
	Fix the directed Euler circuits in \(T\) and a sequence of proper
	two-edge cuts that yields \(G'\). At each cut, the current Euler
	circuit enters and leaves each shore exactly once. The visits to
	each shore therefore form a single cyclic block, so no two vertices
	on opposite shores interlace. Closing the trail on each shore with
	the new directed path gives an Euler circuit whose interlacement
	graph is the induced subgraph on the vertices of total degree four
	on that shore. Thus the disjoint union of the interlacement graphs
	remains \(H_T\) throughout the process. In particular, the vertices
	of each connected component of \(H_T\) all lie in one component
	of \(G'\).
	
	Suppose a component \(C\) of \(G'\) contains vertices from at least
	two connected components of \(H_T\), and let \(K\) be one of them.
	For any \(v\in V_4(C)\setminus V(K)\), the two visits to \(v\) divide
	the cyclic Euler word of \(C\) into two intervals. Since \(v\) has
	no neighbor in \(K\), the two visits to each vertex of \(K\) lie
	together in one of the two intervals. Vertices of \(K\) whose visits
	lie in different intervals cannot interlace. Since \(K\) is connected,
	all visits to \(K\) lie in one interval. Hence both visits to \(v\)
	lie in a single gap between consecutive visits to vertices of \(K\).
	
	Choose a gap containing a visit to a vertex of
	\(V_4(C)\setminus V(K)\), and let \(X\) be the set of vertices
	visited in that gap. By the preceding argument, every vertex of
	total degree four in \(X\) has both visits in the gap. Each vertex
	of total degree two is visited only once. Hence the only arcs
	crossing between \(X\) and \(V(C)\setminus X\) are the arc entering
	the gap and the arc leaving it. Both shores contain a vertex of
	total degree four, so this is a proper two-edge cut, contrary to
	the assumption that \(G'\) is terminal.
	
	Consequently, the nonempty sets \(V_4(C)\), as \(C\) ranges over the
	components of \(G'\), are precisely the vertex sets of the connected
	components of \(H_T\). Counting those of odd cardinality gives
	\(\odd(G')=o(H_T)\).
\end{proof}

\begin{remark}\label{rem01}
	Fixing \(T\) in Lemma~\ref{lem:cut} shows that \(\odd(G')\) has the
	same value for every terminal digraph \(G'\) of \(G\). Fixing \(G'\)
	shows that \(o(H_T)\) is independent of the choice of directed
	Euler circuits.
\end{remark}

For a connected \(2\)-regular digraph \(D\) on \(n\) vertices, define
\begin{align*}
	\mu(D)
	&= \min_{T_1,T_2}
	\bigl|\{v\in V(D): T_1,T_2
	\text{ use the same pairing at }v\}\bigr|,\\
	\beta_D
	&= \max_B \bigl\{\odd((D^B)')-|B|\bigr\}.
\end{align*}
The minimum is taken over all pairs of directed Euler circuits of
\(D\), and the maximum over all directed partial transition systems
\(B\) on \(D\). Here \((D^B)'\) is any terminal digraph of \(D^B\).
By Remark~\ref{rem01}, the value of \(\odd((D^B)')\) is independent
of which terminal digraph is chosen.

The digraph \(D\) has two orthogonal directed Euler circuits if and
only if \(\mu(D)=0\). The empty partial transition system contributes
\(\odd(D')\geq 0\) to the maximum, so \(\beta_D\geq 0\).
Since \eqref{eq:abj} requires every term in the maximum to be
nonpositive, it is equivalent to \(\beta_D=0\).

For a simple graph \(H\), let \(\nu(H)\) denote the number of edges
in a maximum matching of \(H\).

\begin{lemma}[\cite{lovaszplummer}]
	\label{lem:tutte-berge}
	For every finite graph \(H\),
	\[
	|V(H)|-2\nu(H)
	=\max_{X\subseteq V(H)}\{o(H-X)-|X|\}.
	\]
\end{lemma}

\begin{lemma}\label{lem:matching}
	Let \(D\) be a connected \(2\)-regular digraph on \(n\) vertices. Then
	\begin{equation}\label{eq:graphmatching}
		\beta_D=n-2\min_T \nu(H_T),
	\end{equation}
	where the minimum is over all directed Euler circuits of \(D\).
	In particular, \(D\) satisfies \eqref{eq:abj} if and only if \(H_T\)
	has a perfect matching for every directed Euler circuit \(T\) of \(D\).
\end{lemma}

\begin{proof}
	Fix a directed partial transition system \(B\) with domain
	\(S\subseteq V(D)\). Choose a directed Euler circuit in each component
	of \(D^B\), and regard these circuits as a circuit partition of the arcs
	of \(D\). For each vertex outside \(S\), all incident arcs lie in a
	single circuit of this partition.
	
	Whenever the partition has more than one circuit, connectivity of
	\(D\) implies that two different circuits share a vertex. This vertex
	lies in \(S\), since joining circuits preserves the property that all
	arcs incident with each vertex outside \(S\) belong to a single circuit.
	Switching the pairing at the shared vertex joins the two circuits.
	Repeating this operation yields a directed Euler circuit \(T\) of \(D\).
	
	At each join, the two cyclic words are concatenated at the shared
	vertex. This preserves the cyclic order of visits outside \(S\) within
	each input circuit. The visits from the two input circuits occupy
	separate cyclic blocks, so vertices outside \(S\) from different input
	circuits cannot interlace. It follows that \(H_T-S\) is the disjoint
	union of the interlacement graphs of the chosen circuits of \(D^B\).
	By Lemma~\ref{lem:cut},
	\[
	\odd((D^B)')=o(H_T-S).
	\]
	
	Conversely, given a directed Euler circuit \(T\) of \(D\) and a set
	\(S\subseteq V(D)\), let \(B\) specify the pairings of \(T\) at the
	vertices in \(S\). The circuit \(T\) then lifts to a directed Euler
	circuit of \(D^B\), whose interlacement graph is \(H_T-S\).
	Lemma~\ref{lem:cut} again gives \(\odd((D^B)')=o(H_T-S)\).
	
	Since \(|B|=|S|\), the two directions give
	\[
	\beta_D
	=\max_T\max_{S\subseteq V(D)}\{o(H_T-S)-|S|\}.
	\]
	For each fixed \(T\), Lemma~\ref{lem:tutte-berge} applied to \(H_T\)
	shows that the inner maximum equals \(n-2\nu(H_T)\). Taking the maximum over \(T\) yields
	\eqref{eq:graphmatching}. Since \(n-2\nu(H_T)\geq 0\) for every \(T\), we have
	\(\beta_D=0\) if and only if \(H_T\) has a perfect matching
	for every directed Euler circuit \(T\) of \(D\).
	As \(\beta_D=0\) is equivalent to \eqref{eq:abj}, this proves
	the last assertion.
\end{proof}

\section{The family of counterexamples}\label{sec:construction}

Fix an odd integer \(r\geq 3\), and let \(W_0,W_1,\ldots,W_r\)
be pairwise disjoint ordered vertex sets of positive odd sizes
\(a_0,a_1,\ldots,a_r\), respectively. Define
\(D=D(r;a_0,\ldots,a_r)\) from the cyclic word
\begin{equation}\label{eq:word}
	W_0\,W_1\,\cdots\,W_r\,W_0\,W_r\,\cdots\,W_1.
\end{equation}
Expand each occurrence of \(W_i\) in its fixed order. For each
pair of consecutive positions, add a separate arc from the
first vertex to the second, with the last position followed
by the first. Consecutive positions contain distinct vertices,
so \(D\) is loopless. Each vertex occurs twice and therefore has
indegree and outdegree two. Reading the cyclic word traverses
each arc once and gives a directed Euler circuit \(T_0\).
In particular, \(D\) is connected.

Equivalently, start with the bidirected \((r+1)\)-cycle whose
vertices are labelled \(W_0,\ldots,W_r\) in cyclic order. Replace
the vertex labelled \(W_i\) by a directed path through \(W_i\)
in its fixed order, and double each arc of the path. Each cycle
arc from \(W_i\) to \(W_j\) becomes an arc from the last vertex
of the path on \(W_i\) to the first vertex of the path on \(W_j\).

In \(H_{T_0}\), each \(W_i\) induces a clique. Indeed, any two
vertices of \(W_i\) occur in the same order in both copies of
\(W_i\), so their visits alternate. Each of the two intervals
between the copies of \(W_0\) contains one copy of every other
\(W_i\). Thus every vertex of \(W_0\) interlaces with every vertex
of \(W_i\) for \(i\ne 0\). For \(1\leq i<j\leq r\), the first
copy of \(W_i\) precedes the first copy of \(W_j\), and the
second copies occur in the reverse order. Hence there are no
edges between \(W_i\) and \(W_j\) in \(H_{T_0}\).

When \(a_0=\cdots=a_r=1\), the digraph \(D\) is the bidirected
cycle \(\Gamma_{r+1}\) studied by Ellingham and Ellis-Monaghan
\cite{ellinghamellismonaghan2025}. This cycle has no orthogonal
pair of directed Euler circuits. In Theorem~\ref{thm:family}
below, we show that the singleton case violates \eqref{eq:abj}
and that, when all \(a_i\geq r\), the expanded digraph satisfies
\eqref{eq:abj} and still has no orthogonal pair.

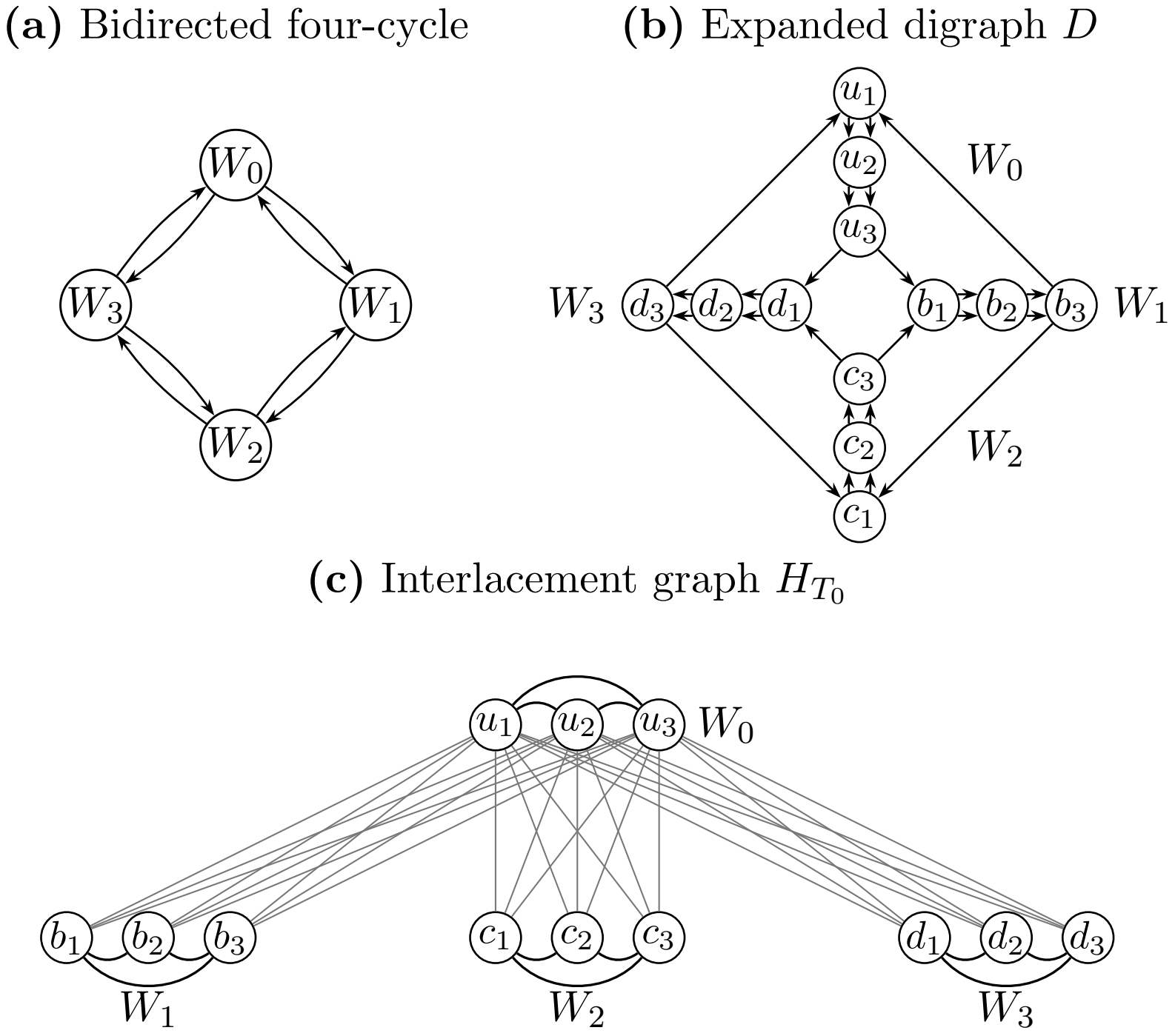
\begin{figure}[!htb]
	\centering
	\begin{tikzpicture}[
		scale=1.0, transform shape,
		group/.style={circle,draw,fill=white,line width=0.55pt,
			minimum size=6.3mm,inner sep=0pt,font=\small},
		vertex/.style={circle,draw,fill=white,line width=0.5pt,
			minimum size=4.55mm,inner sep=0pt,font=\footnotesize},
		arc/.style={-{Stealth[length=1.45mm,width=1.0mm]},line width=0.52pt},
		clique edge/.style={line width=0.62pt},
		join edge/.style={black!53,line width=0.39pt},
		panel title/.style={font=\small,inner sep=0pt},
		group label/.style={font=\small,inner sep=0pt}
		]
		
		\begin{scope}[shift={(2.17,-0.24)}]
			\node[panel title] at (0,2.48) {\textbf{(a)} Bidirected four-cycle};
			\foreach \i/\x/\y in {0/0/1.25,1/1.25/0,2/0/-1.25,3/-1.25/0} {
				\node[group] (W\i) at (\x,\y) {\(W_\i\)};
			}
			\foreach \i/\j in {0/1,1/2,2/3,3/0} {
				\draw[arc] (W\i) to[bend left=9] (W\j);
				\draw[arc] (W\j) to[bend left=9] (W\i);
			}
		\end{scope}
		
		\begin{scope}[shift={(7.74,-0.24)}]
			\node[panel title] at (0,2.48) {\textbf{(b)} Expanded digraph \(D\)};
			\foreach \j/\outer/\inner in {1/1.89/0.66,2/1.275/1.275,3/0.66/1.89} {
				\node[vertex] (a\j) at (0,\outer) {\(u_\j\)};
				\node[vertex] (b\j) at (\inner,0) {\(b_\j\)};
				\node[vertex] (c\j) at (0,-\outer) {\(c_\j\)};
				\node[vertex] (d\j) at (-\inner,0) {\(d_\j\)};
			}
			\foreach \u/\v in {a3/b1,a3/d1,b3/a1,b3/c1,c3/b1,c3/d1,d3/a1,d3/c1} {
				\draw[arc] (\u) -- (\v);
			}
			\foreach \s/\outward/\inward in {a/-90/90,b/0/180,c/90/-90,d/180/0} {
				\foreach \i/\j in {1/2,2/3} {
					\foreach \offset in {-24,24} {
						\pgfmathtruncatemacro{\tailangle}{\outward+\offset}
						\pgfmathtruncatemacro{\headangle}{\inward-\offset}
						\draw[arc] (\s\i.\tailangle) -- (\s\j.\headangle);
					}
				}
			}
			\node[group label,anchor=west] at (0.94,1.28) {\(W_0\)};
			\node[group label,anchor=west] at (2.25,0) {\(W_1\)};
			\node[group label,anchor=west] at (0.94,-1.28) {\(W_2\)};
			\node[group label,anchor=east] at (-2.25,0) {\(W_3\)};
		\end{scope}
		
		\begin{scope}[shift={(5.22,-4.03)}]
			\node[panel title] at (0,1.32)
			{\textbf{(c)} Interlacement graph \(H_{T_0}\)};
			\begin{scope}[yshift=0.04cm]
				\foreach \j/\x in {1/-0.73,2/0,3/0.73} {
					\node[vertex] (ha\j) at (\x,0) {\(u_\j\)};
					\node[vertex] (hb\j) at (-3.83+\x,-1.90) {\(b_\j\)};
					\node[vertex] (hc\j) at (\x,-1.90) {\(c_\j\)};
					\node[vertex] (hd\j) at (3.83+\x,-1.90) {\(d_\j\)};
				}
				\foreach \i in {1,2,3} {
					\foreach \s in {b,c,d} {
						\foreach \j in {1,2,3} {
							\draw[join edge] (ha\i) -- (h\s\j);
						}
					}
				}
				\draw[clique edge] (ha1) to[bend left=36] (ha2);
				\draw[clique edge] (ha2) to[bend left=36] (ha3);
				\draw[clique edge] (ha1) to[bend left=49] (ha3);
				\foreach \s in {b,c,d} {
					\draw[clique edge] (h\s1) to[bend right=36] (h\s2);
					\draw[clique edge] (h\s2) to[bend right=36] (h\s3);
					\draw[clique edge] (h\s1) to[bend right=49] (h\s3);
				}
				\node[group label,anchor=west] at (1.06,0) {\(W_0\)};
				\node[group label] at (-3.83,-2.54) {\(W_1\)};
				\node[group label] at (0,-2.54) {\(W_2\)};
				\node[group label] at (3.83,-2.54) {\(W_3\)};
			\end{scope}
		\end{scope}
		
	\end{tikzpicture}
	\caption{The construction for \(r=3\) and \(a_0=a_1=a_2=a_3=3\).
		(a) The bidirected four-cycle with vertices labelled \(W_0,\ldots,W_3\).
		(b) The expanded digraph \(D\). The vertex labelled \(W_i\) in~(a)
		is replaced by a directed path on \(W_i\) with each path arc doubled.
		Each arc in~(a) becomes an arc from the last vertex of the path
		replacing its tail to the first vertex of the path replacing its head.
		(c) The interlacement graph \(H_{T_0}\) of the Euler circuit given by
		\eqref{eq:word}. The curved edges form the four triangles, and the
		straight edges join every vertex of \(W_0\) to every vertex of
		\(W_1\cup W_2\cup W_3\).}
	\label{fig:quotients}
\end{figure}

Figure~\ref{fig:quotients} illustrates the construction for
\(r=3\) and \(a_0=a_1=a_2=a_3=3\), showing the bidirected
four-cycle, the expanded digraph \(D\), and the interlacement
graph \(H_{T_0}\).

\begin{theorem}\label{thm:family}
	For every odd \(r\geq 3\) and all positive odd \(a_0,\ldots,a_r\),
	let \(D=D(r;a_0,\ldots,a_r)\), \(n=\sum_{i=0}^r a_i\) and
	\(a=\min_i a_i\). Then
	\begin{equation}\label{eq:graphgap}
		\mu(D)=r-1,\qquad \beta_D=\max\{0,r-a\}.
	\end{equation}
	In particular, \(D\) has no two orthogonal directed Euler circuits,
	and it satisfies \eqref{eq:abj} if and only if every \(a_i\geq r\).
\end{theorem}

\begin{proof}
	For \(F\subseteq V(D)\), switch the pairing of \(T_0\) at each
	vertex of \(F\), and let \(p(F)=\{i: |F\cap W_i|\text{ is odd}\).
	In the principal submatrix \(A_{T_0}[F]\), any two indices from the
	same \(W_i\) form the invertible principal block
	\(J=\bigl(\begin{smallmatrix}0&1\\1&0\end{smallmatrix}\bigr)\).
	Let \(R\) be the block formed by these two rows and the columns
	indexed by the remaining vertices. The two rows of \(R\) are
	identical, so \(R^{\mathsf T}J^{-1}R=0\) over \(\Ftwo\).
	Thus eliminating \(J\) by taking its Schur complement preserves
	nullity and leaves the original principal submatrix on the
	remaining indices.
	
	Eliminating pairs within each \(W_i\) leaves the adjacency matrix
	of the subgraph induced by \(p(F)\) in the star on
	\(\{0,1,\ldots,r\}\) with center \(0\). When \(p(F)=\varnothing\),
	the remaining matrix is empty and has nullity zero. A nonempty
	induced subgraph of the star has nonsingular adjacency matrix
	precisely when it is a single edge. Indeed, an induced subgraph
	with no edges has a zero adjacency matrix, and a star with at
	least two leaves has two identical rows. By \eqref{eq:cl}, the
	switches at \(F\) give a directed Euler circuit precisely when
	\begin{equation}\label{eq:patterns}
		p(F)=\varnothing
		\qquad\text{or}\qquad
		p(F)=\{0,i\}\quad\text{for some }i\in\{1,\ldots,r\}.
	\end{equation}
	
	Let \(F_1,F_2\) be the sets of vertices at which two directed Euler
	circuits differ in their pairings from \(T_0\). Both sets satisfy
	\eqref{eq:patterns}. Since
	\(p(F_1\triangle F_2)=p(F_1)\triangle p(F_2)\), this pattern has at
	most two elements. Thus at least \(r-1\) of the sets \(W_i\) have
	even intersection with \(F_1\triangle F_2\). Each such set has odd
	order and therefore contains at least one vertex outside
	\(F_1\triangle F_2\). The two circuits use the same pairing at
	each of these vertices, giving \(\mu(D)\geq r-1\).
	
	For equality, take \(F_1=\varnothing\) and let \(F_2\) contain all
	of \(W_0\cup W_1\) and all but one vertex of each other \(W_i\).
	Then \(p(F_2)=\{0,1\}\), so \(F_2\) satisfies \eqref{eq:patterns}.
	The two resulting circuits agree at exactly the \(r-1\) vertices
	outside \(F_2\). This proves the first equality in \eqref{eq:graphgap}.
	
	Let \(T\) be a directed Euler circuit, and let \(F\) be the set of
	vertices where its pairing differs from that of \(T_0\). By
	\eqref{eq:cl} applied to \(\{u,v\}\), two distinct vertices \(u,v\)
	interlace in \(T\) precisely when switching the pairings at both
	vertices gives another directed Euler circuit. Equivalently,
	\(p(F\triangle\{u,v\})\) must satisfy \eqref{eq:patterns}.
	If \(u\) and \(v\) belong to the same \(W_i\), the two switches leave
	\(p(F)\) unchanged. Thus each \(W_i\) induces a clique in \(H_T\).
	
	If \(p(F)=\varnothing\), the switches at vertices in distinct sets
	give an allowed pattern precisely when one of those sets is \(W_0\).
	Hence the adjacencies between the cliques form a star with center
	\(W_0\). If \(p(F)=\{0,i\}\), switching at one vertex of \(W_i\)
	and one vertex of \(W_0\) gives the empty pattern. Switching at
	one vertex of \(W_i\) and one vertex of \(W_j\), where
	\(j\notin\{0,i\}\), gives the pattern \(\{0,j\}\). All other pairs
	of switches at vertices in distinct sets give forbidden patterns.
	Hence the star in this case has center \(W_i\). Every \(W_i\) occurs as the center of some \(H_T\).
	For \(i=0\), take \(F=\varnothing\). For \(i\ne 0\), take
	\(F\) to consist of one vertex from \(W_0\) and one from
	\(W_i\), so that \(p(F)=\{0,i\}\).
	
	Suppose \(W_i\) is the center and has order \(c=a_i\). There are
	\(r\) odd leaf cliques, each joined completely to the center.
	A matching has at most \(c\) edges between the center and the
	leaves. If \(c<r\), at least \(r-c\) leaf cliques have no vertex
	matched to the center. Each such leaf clique has odd order and
	therefore contributes at least one unmatched vertex.
	
	Choose \(\min(c,r)\) distinct leaf cliques and match one
	vertex from each to a different vertex of the center clique.
	Then take a maximum matching on the remaining vertices of
	each clique.
	The center has \(c-\min(c,r)\) remaining vertices, an even number
	since both \(c\) and \(r\) are odd. Each leaf clique used in the
	first step also has an even number of remaining vertices. Each
	of the other leaf cliques contributes exactly one unmatched vertex.
	It follows that
	\[
	n-2\nu(H_T)=\max\{0,r-a_i\}.
	\]
	Since every center occurs, Lemma~\ref{lem:matching} gives
	\[
	\beta_D=\max_{0\leq i\leq r}\max\{0,r-a_i\}
	=\max\{0,r-a\}.
	\]
	
	For an explicit witness when \(a_i<r\), choose a directed Euler
	circuit \(T\) for which \(W_i\) is the center, and let \(B\) specify
	the pairings of \(T\) at the vertices of \(W_i\). Then \(H_T-W_i\)
	is the disjoint union of the \(r\) odd leaf cliques. By the proof
	of Lemma~\ref{lem:matching},
	\[
	\odd((D^B)')=o(H_T-W_i)=r>a_i=|B|.
	\]
\end{proof}

\begin{proof}[Proof of Theorem~\ref{thm:main}]
	Let \(n\geq 12\) be even and take \(D=D(3;n-9,3,3,3)\).
	All four path orders are odd and at least three, and their sum is
	\(n\). By construction, \(D\) is connected, loopless and
	\(2\)-regular. Theorem~\ref{thm:family} gives \(\mu(D)=2\) and
	\(\beta_D=0\). Hence \(D\) satisfies \eqref{eq:abj} and has no two
	orthogonal directed Euler circuits.
\end{proof}

\section{Tight 2-matroids and delta-matroid diameter}
\label{sec:multimatroids}

\subsection{Tight 2-matroids and their minors}

A \emph{carrier} is a pair \((U,\Omega)\), where \(U\) is a finite set
and \(\Omega\) is a partition of \(U\). The members of \(\Omega\) are
called \emph{skew classes}. A set \(S\subseteq U\) is a
\emph{subtransversal} if it contains at most one element of each
skew class, and a \emph{transversal} if it contains exactly one
element of each skew class. We write \(\mathcal S(\Omega)\) for the
set of all subtransversals.

A \emph{\(2\)-matroid} is a triple \(Q=(U,\Omega,\rho)\),
where \((U,\Omega)\) is a carrier whose skew classes all have
size two and \(\rho\colon\mathcal S(\Omega)\to\mathbb Z_{\geq 0}\)
satisfies the following conditions \cite{multi1,multi2}.
\begin{enumerate}
	\item For every transversal \(T\), the restriction of \(\rho\) to
	the subsets of \(T\) is the rank function of a matroid on \(T\).
	\item For every \(S\in\mathcal S(\Omega)\) and every skew class
	\(\{x,y\}\in\Omega\) disjoint from \(S\), we have
	\[
	\bigl(\rho(S\cup\{x\})-\rho(S)\bigr)
	+\bigl(\rho(S\cup\{y\})-\rho(S)\bigr)\geq 1.
	\]
\end{enumerate}
A subtransversal \(I\) is \emph{independent} if \(\rho(I)=|I|\)
and \emph{dependent} otherwise. A \emph{circuit} is an
inclusion-minimal dependent subtransversal, and a \emph{base} is an
inclusion-maximal independent subtransversal.
The second axiom ensures that an independent subtransversal missing
a skew class can be extended by an element of that class. Hence every
base is a transversal. Write \(\mathcal B(Q)\) for the set of bases
and put \(n=|\Omega|\).

The \(2\)-matroid \(Q\) is \emph{tight} if, whenever a subtransversal
\(S\) meets all but one skew class \(\omega\), exactly one element
\(x\in\omega\) satisfies \(\rho(S\cup\{x\})=\rho(S)\)
\cite{multi3}. In particular, if \(B\) is a base and
\(\omega\in\Omega\), replacing the element of \(B\cap\omega\) by
the other element of \(\omega\) gives a dependent transversal.
The unique circuit in this new transversal is the
\emph{fundamental circuit} of \(\omega\) with respect to \(B\).
It is also the unique circuit contained in \(B\cup\omega\).

For \(S\in\mathcal S(\Omega)\), put
\[
\Omega(S)=\{\omega\in\Omega:\omega\cap S\ne\varnothing\}.
\]
The \emph{minor} \(Q|S\) has the skew classes
\(\Omega\setminus\Omega(S)\), with their union as its ground set and
with rank function
\[
\rho_{Q|S}(X)=\rho(X\cup S)-\rho(S)
\]
for \(X\in\mathcal S(\Omega\setminus\Omega(S))\) \cite{multi2}. If \(Q\) is tight, then so is \(Q|S\).
Indeed, adjoining \(S\) to a subtransversal that misses exactly one
skew class of the minor gives a subtransversal that misses just that
class in \(Q\), and the rank increments in that class are the same.

A \emph{separator} of \(Q\) is a union \(K\) of skew classes such that
\[
\rho(X)=\rho(X\cap K)+\rho(X\setminus K)
\qquad\text{for every }X\in\mathcal S(\Omega).
\]
The inclusion-minimal nonempty separators are the ground sets of the
\emph{components} of \(Q\), and they partition \(U\)
\cite{multi2}. A \(2\)-matroid is \emph{connected} if its only separators are
\(\varnothing\) and \(U\). We count the size of a component by its number
of skew classes. In particular, \(\odd(Q|S)\) is the number of
components of \(Q|S\) with an odd number of skew classes. The minor
with no skew classes has no components.

\subsection{Covering deficiency and the diameter}

For a tight \(2\)-matroid \(Q\), define the \emph{covering deficiency}
and the \emph{odd-component bound} by
\begin{align}
	\delta(Q)&=\min_{B_1,B_2\in\mathcal B(Q)}
	|U\setminus(B_1\cup B_2)|, \label{eq:deficiency}\\
	\beta(Q)&=\max_{S\in\mathcal S(\Omega)}
	\{\odd(Q|S)-|S|\}. \label{eq:multibound}
\end{align}
The covering deficiency counts the fewest elements that two bases
can leave uncovered. In \eqref{eq:multibound}, the cost \(|S|\)
is the number of skew classes removed in forming \(Q|S\).

Bouchet discusses a min--max equality following Proposition~8.1
of \cite{multi1}. The proposition uses \(k(Q\|S)\),
and the preceding paragraph defines \(k(Q)\) as the number of
minimal nonempty separators. The operation \(Q\|S\) and the
precise min--max equality are left unspecified there.
Problem~\ref{prob:tight} uses the odd-component bound in
\eqref{eq:multibound}, which counts components of \(Q|S\)
with an odd number of skew classes and subtracts \(|S|\).

A \emph{delta-matroid} is a pair \(M=(E,\mathcal F)\), where
\(E\) is a finite set and \(\mathcal F\) is a nonempty family of
subsets of \(E\), called \emph{feasible sets}. The family satisfies
the symmetric exchange axiom. For every \(F_1,F_2\in\mathcal F\)
and every \(u\in F_1\triangle F_2\), there is a
\(v\in F_1\triangle F_2\), possibly equal to \(u\), such that
\(F_1\triangle\{u,v\}\in\mathcal F\). The delta-matroid is
\emph{even} if all its feasible sets have the same cardinality
parity. For \(A\subseteq E\), the \emph{twist} of \(M\) by \(A\)
is the delta-matroid
\[
M*A=(E,\{F\triangle A:F\in\mathcal F\}).
\]

Label the two elements of each skew class \(v\in\Omega\) by
\(v^0,v^1\). Each base \(B\) determines a set
\[
F_B=\{v\in\Omega:v^1\in B\}.
\]
Bouchet's correspondence \cite{multi1,multi3} states that
\[
M=(\Omega,\mathcal F),
\qquad \mathcal F=\{F_B:B\in\mathcal B(Q)\},
\]
is an even delta-matroid when \(Q\) is tight, and every even
delta-matroid arises in this way. Exchanging the labels in the
classes indexed by \(A\subseteq\Omega\) replaces \(M\) by
\(M*A\).

The \emph{diameter} of \(M\) is
\[
\diam(M)=\max_{F_1,F_2\in\mathcal F}|F_1\triangle F_2|.
\]
On a skew class where two bases \(B_1,B_2\) choose different
elements, they cover both elements. On each other class, they leave
one element uncovered. The classes where they make different
choices are exactly those in \(F_{B_1}\triangle F_{B_2}\).
Consequently,
\begin{equation}\label{eq:diamdef}
	\delta(Q)=n-\diam(M).
\end{equation}

For a base \(B\) of the tight \(2\)-matroid \(Q\), the
\emph{fundamental graph} \(H_B\) has vertex set \(\Omega\).
Two distinct skew classes \(u,v\) are adjacent if switching
the choices of \(B\) in both classes gives another base.
This agrees with Bouchet's fundamental-circuit definition
\cite{multi3}, with the vertices indexed by skew classes.
To see the equivalence, write \(b_v\) for the element of
\(B\cap v\) and \(b_v'\) for the other element of \(v\). Let \(C\) be the unique
circuit in \((B\setminus\{b_v\})\cup\{b_v'\}\). If \(C\) contains
the element \(b_u\) of \(B\cap u\), removing \(b_u\) leaves an
independent subtransversal missing just the class \(u\). Adding
\(b_u\) back restores \(C\), so tightness implies that choosing
the other element of \(u\) completes a base. If \(C\) does not
contain \(b_u\), it remains present after the switch in \(u\), and
the resulting transversal is dependent.

For a feasible set \(F\) of an even delta-matroid \(M=(E,\mathcal F)\),
its \emph{fundamental graph} \(G_F\) has vertex set \(E\).
Distinct vertices \(u,v\) are adjacent precisely when
\(F\triangle\{u,v\}\in\mathcal F\). Under the correspondence above,
switching the choices of \(B\) in \(u,v\) changes \(F_B\) to
\(F_B\triangle\{u,v\}\), so \(H_B=G_{F_B}\).

\begin{lemma}[{\cite{multi2}}]
	\label{lem:independent-minor}
	Let \(Q\) be a tight \(2\)-matroid. For every subtransversal
	\(S\), there is an independent subtransversal \(I\) meeting
	exactly the same skew classes as \(S\) such that \(Q|S=Q|I\).
\end{lemma}

\begin{lemma}[\cite{multi3}]
	\label{lem:minor-fundamental}
	Let \(Q\) be a tight \(2\)-matroid, and let \(B\) be a base of \(Q\).
	\begin{enumerate}
		\item[(i)] If \(I\subseteq B\) and \(X=\Omega(I)\), then
		\(B\setminus I\) is a base of \(Q|I\), and its fundamental
		graph is \(H_B-X\).
		
		\item[(ii)] The vertex sets of the connected components of \(H_B\)
		are exactly the sets of skew classes of the components of \(Q\).
	\end{enumerate}
\end{lemma}

\begin{lemma}[{\cite{thesis}}]
	\label{lem:geelen-diameter}
	Let \(M=(E,\mathcal F)\) be an even delta-matroid. Then for every \(F\in\mathcal F\)
	\[
	\diam(M)\leq 2\nu(G_F).
	\]
\end{lemma}

The next proposition expresses the odd-component bound
\(\beta(Q)\) in terms of matchings in the fundamental graphs.
Together with Geelen's diameter bound, this yields the
comparison with \(\delta(Q)\).

\begin{proposition}\label{prop:generalbound}
	For every tight \(2\)-matroid \(Q\) on \(n\) skew classes,
	\begin{equation}\label{eq:multimatching}
		\beta(Q)=n-2\min_{B\in\mathcal B(Q)}\nu(H_B)
		\leq \delta(Q).
	\end{equation}
	Moreover, \(\delta(Q)=\beta(Q)\) holds if and only if the
	associated even delta-matroid \(M=(\Omega,\mathcal F)\)
	satisfies the identity in Conjecture~\ref{prob:diameter},
	namely
	\begin{equation}\label{eq:conjecture}
		\diam(M)=2\min_{F\in\mathcal F}\nu(G_F).
	\end{equation}
\end{proposition}

\begin{proof}
	Let \(S\in\mathcal S(\Omega)\). By Lemma~\ref{lem:independent-minor},
	choose an independent subtransversal \(I\) such that \(Q|S=Q|I\)
	and \(\Omega(S)=\Omega(I)\). Extend \(I\) to a base \(B\) and
	put \(X=\Omega(I)\). By Lemma~\ref{lem:minor-fundamental}(i),
	\(B\setminus I\) is a base of \(Q|I\) with fundamental graph
	\(H_B-X\). By part~(ii), each component of \(Q|I\) has as many
	skew classes as the corresponding connected component of
	\(H_B-X\) has vertices. It follows that
	\[
	\odd(Q|S)=o(H_B-X)
	\qquad\text{and}\qquad |S|=|X|.
	\]
	
	Conversely, given any base \(B\) and any \(X\subseteq\Omega\),
	let \(S\) consist of the elements of \(B\) in the skew classes
	of \(X\). Then \(S\subseteq B\) and \(\Omega(S)=X\), so
	Lemma~\ref{lem:minor-fundamental} gives the same two equalities.
	The two directions, together with Lemma~\ref{lem:tutte-berge},
	give
	\[
	\begin{aligned}
		\beta(Q)
		&=\max_{B\in\mathcal B(Q)}
		\max_{X\subseteq\Omega}\{o(H_B-X)-|X|\}\\
		&=\max_{B\in\mathcal B(Q)}\{n-2\nu(H_B)\}\\
		&=n-2\min_{B\in\mathcal B(Q)}\nu(H_B).
	\end{aligned}
	\]
	Using \eqref{eq:diamdef} and \(H_B=G_{F_B}\), we obtain
	\[
	\delta(Q)-\beta(Q)
	=2\min_{F\in\mathcal F}\nu(G_F)-\diam(M).
	\]
	By Lemma~\ref{lem:geelen-diameter}, the right-hand side is
	nonnegative, which proves \(\beta(Q)\leq\delta(Q)\). It is zero
	precisely when \eqref{eq:conjecture} holds.
\end{proof}

\subsection{Eulerian 2-matroids from the counterexamples}

For a connected \(2\)-regular digraph \(D\), let \(Q_D\) be the
\emph{Eulerian \(2\)-matroid} whose skew class at each vertex
consists of its two directed pairings. A transversal chooses a
pairing at every vertex and is a base exactly when the resulting
arc partition is a single directed Euler circuit.
The \(2\)-matroid \(Q_D\) is tight \cite{multi1}.
We identify its skew classes with the vertices of \(D\).

Use a reference directed Euler circuit \(T_0\) to label the
pairing it uses at each vertex by \(0\) and the other pairing
by \(1\). Thus a feasible set records the vertices where an
Euler circuit uses the other pairing. By \eqref{eq:cl}, the
associated even delta-matroid \(M_D=(V(D),\mathcal F_D)\) has
\[
\mathcal F_D
=\{F\subseteq V(D):A_{T_0}[F]\text{ is nonsingular over }\Ftwo\}.
\]
Here the empty principal submatrix is regarded as nonsingular.
A delta-matroid is \emph{binary} if, for some twist of it,
the feasible sets are precisely the index sets of the
nonsingular principal submatrices of a symmetric matrix
over \(\Ftwo\) indexed by its ground set \cite{gim}. In particular, \(M_D\) is binary, with the zero-diagonal
symmetric matrix \(A_{T_0}\) giving such a representation directly.

Two bases of \(Q_D\) leave one element uncovered at each vertex
where their Euler circuits use the same pairing. Thus
\(\delta(Q_D)=\mu(D)\). The fundamental graph of the base for
an Euler circuit \(T\) is \(H_T\), since by \eqref{eq:cl}
switching the pairings at two distinct vertices gives another
Euler circuit exactly when those vertices interlace in \(T\).
Lemma~\ref{lem:matching} and Proposition~\ref{prop:generalbound}
now give
\begin{equation}\label{eq:identify}
	\beta(Q_D)=\beta_D.
\end{equation}
In particular, \(D\) satisfies \eqref{eq:abj} if and only if
\(\beta(Q_D)=0\).

\Needspace{11\baselineskip}
\begin{theorem}\label{thm:gap}
	For \(D=D(r;a_0,\ldots,a_r)\), with \(r\geq3\) odd, all \(a_i\)
	positive and odd, and \(a=\min_i a_i\), the connected tight
	Eulerian \(2\)-matroid \(Q_D\) satisfies
	\begin{align}
		\delta(Q_D)&=r-1, \label{eq:deltaexact}\\
		\beta(Q_D)&=\max\{0,r-a\}, \label{eq:betaexact}\\
		\delta(Q_D)-\beta(Q_D)&=\min\{r-1,a-1\}. \label{eq:exactgap}
	\end{align}
	Hence the gap in \eqref{eq:multimatching} is unbounded, even for
	connected tight Eulerian \(2\)-matroids whose associated
	delta-matroids are binary. In particular, \eqref{eq:conjecture}
	fails in this class.
\end{theorem}

\begin{proof}
	Every interlacement graph \(H_T\) of a member of the family is
	connected, since its nonempty cliques are joined according to
	a star. The correspondence between components of fundamental
	graphs and components of tight \(2\)-matroids shows that
	\(Q_D\) is connected.
	
	Equations~\eqref{eq:deltaexact} and~\eqref{eq:betaexact} follow from
	Theorem~\ref{thm:family}, \(\delta(Q_D)=\mu(D)\), and
	\eqref{eq:identify}. Subtracting gives \eqref{eq:exactgap}.
	If all \(a_i\geq r\), then \(\beta(Q_D)=0\) and
	\(\delta(Q_D)=r-1\), which is unbounded as the odd parameter
	\(r\) increases. For these choices, writing \(n=|V(D)|\) gives
	\[
	\diam(M_D)=n-r+1<n=2\min_{F\in\mathcal F_D}\nu(G_F).
	\]
\end{proof}

\begin{remark}
	Geelen, Iwata and Murota \cite{gim} give a min--max theorem
	for linear delta-covering. Their formula counts odd components
	of a pair of auxiliary linear delta-matroids related to the
	original pair by strong maps and subtracts the corresponding
	distances. For a delta-matroid represented by a skew-symmetric
	matrix, Geelen and Iwata \cite{gi} give an exact diameter formula
	that counts odd components after contracting the added elements
	of an extension, with a penalty of twice the number of
	contracted elements. Theorem~\ref{thm:gap} shows that the bound
	obtained by counting odd components of minors \(Q|S\) of the
	given \(2\)-matroid and subtracting \(|S|\) can underestimate
	the covering deficiency by an arbitrarily large amount.
\end{remark}

\section*{Declarations}

\noindent\textbf{Use of AI tools.}
The authors constructed the initial counterexample drawing on the
bidirected cycles studied by Ellingham and Ellis-Monaghan
\cite{ellinghamellismonaghan2025}. OpenAI's GPT-6.2 Sol suggested a connection between this counterexample and the conjecture of Bouchet recorded by Geelen \cite{thesis}. The authors also used GPT-6.2 Sol to check grammar and
improve the wording of the manuscript, and used ChatGPT to help
draft the TikZ code for Figure~\ref{fig:quotients}. The authors
independently verified the mathematical arguments, reviewed and
revised the manuscript, and take full responsibility for its content.

\section*{Acknowledgements} 
This work is supported by NSFC (No. 12471326).


\begin{thebibliography}{99}
	
	\bibitem{abj}
	L.~D. Andersen, A.~Bouchet, B.~Jackson,
	Orthogonal {A}-trails of 4-regular graphs embedded in surfaces of low genus,
	J. Combin. Theory Ser.~B 66~(2) (1996) 232--246.
	
	\bibitem{bouchet1993}
	A.~Bouchet,
	Compatible Euler tours and supplementary Eulerian vectors,
	European J. Combin. 14~(6) (1993) 513--520.
	
	\bibitem{multi1}
	A.~Bouchet,
	Multimatroids {I}. Coverings by independent sets,
	SIAM J. Discrete Math. 10~(4) (1997) 626--646.
	
	\bibitem{multi2}
	A.~Bouchet,
	Multimatroids {II}. Orthogonality, minors and connectivity,
	Electron. J. Combin. 5~(1) (1998), Research Paper~8.
	
	\bibitem{multi3}
	A.~Bouchet,
	Multimatroids {III}. Tightness and fundamental graphs,
	European J. Combin. 22~(5) (2001) 657--677.
	
	\bibitem{bouchetjackson2000}
	A.~Bouchet, B.~Jackson,
	Parity systems and the delta-matroid intersection problem,
	Electron. J. Combin. 7~(1) (2000), \#R14.
	
	\bibitem{burnsmuche2011}
	J.~Burns, T.~Muche,
	Counting irreducible double occurrence words,
	Congr. Numer. 207 (2011) 181--196.
	
	\bibitem{cl}
	M.~Cohn, A.~Lempel,
	Cycle decomposition by disjoint transpositions,
	J. Combin. Theory Ser.~A 13~(1) (1972) 83--89.
	
	\bibitem{ellinghamellismonaghan2025}
	M.~N. Ellingham, J.~A. Ellis-Monaghan,
	Bi-eulerian embeddings of graphs and digraphs,
	European J. Combin. 129 (2025) 104133.
	
	\bibitem{thesis}
	J.~F. Geelen,
	\emph{Matchings, Matroids and Unimodular Matrices},
	Ph.D. thesis, University of Waterloo, 1995.
	
	\bibitem{gi}
	J.~F. Geelen, S.~Iwata,
	Matroid matching via mixed skew-symmetric matrices,
	Combinatorica 25~(2) (2005) 187--215.
	
	\bibitem{gim}
	J.~F. Geelen, S.~Iwata, K.~Murota,
	The linear delta-matroid parity problem,
	J. Combin. Theory Ser.~B 88~(2) (2003) 377--398.
	
	\bibitem{kotzig1968eulerian}
	A.~Kotzig,
	Eulerian lines in finite 4-valent graphs and their transformations,
	in: P.~Erd\H{o}s, G.~Katona (Eds.),
	\emph{Theory of Graphs} (Proc. Colloq., Tihany, 1966),
	Academic Press, New York, 1968, pp.~219--230.
	
	\bibitem{lovaszplummer}
	L.~Lov{\'a}sz, M.~D. Plummer,
	\emph{Matching Theory},
	Ann. Discrete Math., vol.~29, North-Holland, Amsterdam, 1986.
	
	\bibitem{traldi}
	L.~Traldi,
	Binary nullity, Euler circuits and interlace polynomials,
	European J. Combin. 32~(6) (2011) 944--950.
	
	\bibitem{traldi2015transition}
	L.~Traldi,
	The transition matroid of a 4-regular graph: An introduction,
	European J. Combin. 50 (2015) 180--207.
	
	\bibitem{yanjin2022atrails}
	Q.~Yan, X.~Jin,
	{A}-trails of embedded graphs and twisted duals,
	Ars Math. Contemp. 22~(2) (2022) \#P2.06.
	
\end{thebibliography}
\end{document}